\documentclass[11pt]{article}
\usepackage{amsfonts}
\usepackage{amsthm}
\usepackage{amsmath}
\usepackage{amssymb}
\usepackage{mathtools}
\usepackage{hyperref}
\usepackage{aliascnt}
\usepackage{cleveref}
\usepackage{listings}
\usepackage{xcolor}

\newcommand{\FF}{\mathbb{F}}

\newcommand{\PP}{\mathbb{P}}
\newcommand{\EE}{\mathbb{E}}

\newcommand{\1}{\mathbf{1}}

\DeclareMathOperator{\rank}{rank}
\DeclareMathOperator{\wt}{wt}

\DeclareMathOperator{\Hyp}{Hyp}

\theoremstyle{plain}
\newtheorem{theorem}{Theorem}[section]

\newaliascnt{lemma}{theorem}
\newtheorem{lemma}[lemma]{Lemma}
\aliascntresetthe{lemma}

\newaliascnt{corollary}{theorem}
\newtheorem{corollary}[corollary]{Corollary}
\aliascntresetthe{corollary}

\newaliascnt{proposition}{theorem}
\newtheorem{proposition}[proposition]{Proposition}
\aliascntresetthe{proposition}

\newaliascnt{conjecture}{theorem}

\aliascntresetthe{conjecture}

\theoremstyle{definition}
\newaliascnt{definition}{theorem}

\aliascntresetthe{definition}

\newaliascnt{example}{theorem}

\aliascntresetthe{example}

\theoremstyle{remark}
\newaliascnt{remark}{theorem}
\newtheorem{remark}[remark]{Remark}
\aliascntresetthe{remark}

\crefname{theorem}{Theorem}{Theorems}
\Crefname{theorem}{Theorem}{Theorems}
\crefname{lemma}{Lemma}{Lemmas}
\Crefname{lemma}{Lemma}{Lemmas}
\crefname{corollary}{Corollary}{Corollaries}
\Crefname{corollary}{Corollary}{Corollaries}
\crefname{proposition}{Proposition}{Propositions}
\Crefname{proposition}{Proposition}{Propositions}
\crefname{conjecture}{Conjecture}{Conjectures}
\Crefname{conjecture}{Conjecture}{Conjectures}
\crefname{definition}{Definition}{Definitions}
\Crefname{definition}{Definition}{Definitions}
\crefname{example}{Example}{Examples}
\Crefname{example}{Example}{Examples}
\crefname{remark}{Remark}{Remarks}
\Crefname{remark}{Remark}{Remarks}
\crefname{table}{Table}{Tables}
\Crefname{table}{Table}{Tables}
\crefname{figure}{Figure}{Figures}
\Crefname{figure}{Figure}{Figures}
\crefname{section}{Section}{Sections}
\Crefname{section}{Section}{Sections}
\crefname{equation}{}{}
\Crefname{equation}{Equation}{Equations}

\title{Binary LCD codes of minimum distance three: a probabilistic approach}
\author{Keita~Ishizuka
\thanks{K. Ishizuka is with the Information Technology R\&D Center, Mitsubishi Electric Corporation, Kanagawa, Japan (e-mail: keitaishizuka1994@gmail.com).}}

\begin{document}
\maketitle

\begin{abstract}
We develop a probabilistic method for proving the existence of binary LCD codes with minimum distance at least \(3\).
We select a random subset \(S\) of columns from the parity-check matrix of a Hamming code, so that the code \(C(S)\) with parity-check matrix \(H(S)\) is a shortened Hamming code, and \(C(S)\) is LCD whenever \(M(S) = H(S)H(S)^T\) is nonsingular.
We derive a closed-form expression for the probability that \(M(S)x = 0\) for a fixed nonzero vector \(x\), and hence, by the union bound, an explicit upper bound on the probability that \(M(S)\) is singular.
Using this bound, we prove that for \(m \ge 6\) and \(4m \le s \le 2^m - 1 - 4m\), there exists a binary LCD \([s, s-m, \ge 3]\) code.
We also note an explicit construction that covers the whole range \(m \le s \le 2^m - 1 - m\).
As an application, combined with computer search, we completely determine \(d_2^E(n, n-9)\) for all \(n\), where \(d_2^E(n,k)\) denotes the largest minimum distance among all binary LCD \([n,k]\) codes.
We also determine \(d_2^E(n, n-10)\) for \(597\) previously open values.
\end{abstract}


\section{Introduction}

Linear complementary dual (LCD) codes are codes that intersect their dual codes trivially. Introduced by Massey \cite{massey1992linear} for the two-user binary adder channel, LCD codes have found important applications in cryptography, particularly for protection against side-channel attacks and fault injection attacks \cite{carlet2016complementary}.
A breakthrough result by Carlet et al. \cite{carlet2018equivalence} showed that any code over $\mathbb{F}_q$ is equivalent to some LCD code for $q \geq 4$. This motivates the study of binary and ternary LCD codes, as these are the only fields where the LCD property imposes genuine constraints on the code structure. For binary codes, determining the largest minimum distance $d_2^E(n,k)$ among all LCD $[n,k]$ codes is a fundamental problem.

The determination of $d_2^E(n,n-m)$ has been studied systematically for small codimensions.
For $m \le 8$, the values are completely known through a combination of classification~\cite{harada2019}, explicit bounds~\cite{bouyuklieva2021}, and interplays between finite geometries~\cite{ishizuka2024,ishizuka2026}.
In particular, the author and collaborators~\cite{ishizuka2024} constructed binary LCD codes with minimum distance $\ge 3$ as shortened Hamming codes.
However, to prove the existence of LCD codes with minimum distance $\ge 3$ by this approach, one must search over subsets of the Hamming code's coordinates, and the length $2^m - 1$ of the Hamming code grows exponentially with the codimension $m$.
This makes the determination of larger codimensions via exhaustive computation infeasible.

\paragraph{Our contribution.}
In this paper, we overcome this computational barrier and prove the existence of LCD codes with minimum distance $\ge 3$ by the probabilistic method.
The key idea is that, for the $[n=2^m-1, n-m, 3]$ Hamming code:
(i) select an $s$-subset $S \subset [n]$ of coordinates uniformly at random;
(ii) construct the code $C(S)$ with parity-check matrix $H(S)$, the submatrix of the Hamming parity-check matrix restricted to columns indexed by $S$.
If the probability that $C(S)$ is not LCD is less than $1$, then there exists an $[s, s-m, \ge 3]$ LCD code.

In this way, we obtain an explicit upper bound on the probability that a random subset $S$ fails to yield an LCD code (\cref{cor:union_bound}).
This bound is applied in two directions.
First, by an analytic argument we show that for $m \ge 6$ and $4m \le s \le 2^m - 1 - 4m$, the union bound is strictly less than $1$, establishing the existence of $[s, s-m, \ge 3]$ LCD codes for all such $s$ (\cref{thm:asymptotic}).
Second, combined with computer search for codes with minimum distance $4$, we completely determine $d_2^E(n, n-9)$ for all $n$ (\cref{thm:complete-m9}).
We also record an explicit construction which yields $[s, s-m, \ge 3]$ LCD codes for every $m \ge 6$ and every $m \le s \le 2^m - 1 - m$ (\cref{rem:explicit}).

\paragraph{Organization.}
The remainder of this paper is organized as follows.
In \cref{sec:preliminaries}, we recall basic definitions.
In \cref{sec:main_results}, we develop our probabilistic method and derive the main bound.
In \cref{sec:analytic_bounds}, we establish analytic bounds valid for all codimensions.
In \cref{sec:applications}, we apply the method to codimensions $9$ and $10$.
We conclude with open problems in \cref{sec:conclusion}.

\section{Preliminaries}\label{sec:preliminaries}

\subsection{Linear Codes}

Let $\mathbb{F}_q$ denote the finite field of order $q$, where $q$ is a prime power. An $[n,k]$ code $C$ over $\mathbb{F}_q$ is a $k$-dimensional subspace of $\mathbb{F}_q^n$. Throughout this paper, we consider only binary linear codes and omit the terms ``linear'' and ``binary'' when referring to codes.
For a vector $v = (v_1, \ldots, v_n) \in \mathbb{F}_2^n$, the \emph{Hamming weight} is $\wt(v) = |\{i : v_i \neq 0\}|$.
A code $C\neq \{0\}$ is called \emph{even} if $\wt(c) \equiv 0 \pmod{2}$ for all $c \in C$.
The \emph{minimum distance} of a code $C$ is $d(C) = \min\{\wt(c) : c \in C \setminus \{0\}\}$.
An $[n,k]$ code with minimum distance $d$ is denoted as an $[n,k,d]$ code.
The \emph{weight distribution} of a code $C$ of length $n$ is the sequence $(A_0, A_1, \ldots, A_n)$ where $A_t = |\{c \in C : \wt(c) = t\}|$.
A \emph{generator matrix} $G$ of an $[n,k]$ code $C$ is a $k \times n$ matrix whose rows form a basis for $C$.
A \emph{parity-check matrix} $H$ is an $(n-k) \times n$ matrix such that $C = \{c \in \FF_2^n : Hc^T = 0\}$.

For $x, y \in \mathbb{F}_2^n$, the standard inner product is $\langle x, y \rangle = \sum_{i=1}^n x_i y_i$.
The dual code of $C$ is $C^\perp = \{x \in \mathbb{F}_2^n : \langle x, c \rangle = 0 \text{ for all } c \in C\}$.
A code $C$ is called \emph{linear complementary dual (LCD)} if $C \cap C^\perp = \{0\}$.
We denote by $d_2^E(n,k)$ the largest minimum distance among all binary LCD $[n,k]$ codes.

\begin{theorem}[Massey \cite{massey1992linear}]\label{thm:massey}
A code $C$ with generator matrix $G$ is LCD if and only if $GG^T$ is nonsingular over $\FF_2$.
\end{theorem}

\subsection{Hamming Codes and Extended Hamming Codes}

Let $H$ be the $m \times (2^m-1)$ matrix whose columns are all nonzero vectors of $\FF_2^m$.
The code with parity-check matrix $H$ is the \emph{Hamming code} $\mathcal{H}(m)$, the unique $[2^m-1, 2^m-1-m, 3]$ code up to equivalence.
The \emph{extended Hamming code} $\overline{\mathcal{H}}(m)$ is the $[2^m, 2^m-m-1, 4]$ code obtained by appending an overall parity-check bit.
It is the unique even $[2^m, 2^m-m-1, 4]$ code up to equivalence.

\begin{lemma}\label{lem:weight_extended_hamming}
The weight distribution $(A_t)$ of the extended Hamming code $\overline{\mathcal{H}}(m)$ of length $2^m$ is:
\begin{equation}\label{eq:weight_extended_hamming}
    A_t = \begin{cases}
        \displaystyle\frac{1}{2^{m+1}}\left(2\binom{2^{m}}{t} + (2^{m+1}-2)(-1)^{t/2}\binom{2^{m-1}}{t/2}\right) & \text{if } t \text{ is even},\\[6pt]
        0 & \text{if } t \text{ is odd}.
    \end{cases}
\end{equation}
Equivalently, the weight enumerator polynomial $W(y) = \sum_{t} A_t y^t$ satisfies
\begin{equation}\label{eq:WE_extended_hamming}
W_{\overline{\mathcal{H}}(m)}(y) = \frac{1}{2^{m+1}}\left((1+y)^{2^{m}} + (1-y)^{2^{m}} + (2^{m+1}-2)(1-y^2)^{2^{m-1}}\right).
\end{equation}
\end{lemma}
\begin{proof}
The dual of $\overline{\mathcal{H}}(m)$ is the first-order Reed--Muller code $\mathcal{R}(1,m)$, a $[2^m, m+1, 2^{m-1}]$ code whose nonzero codewords all have weight $2^{m-1}$ except for the all-one word of weight $2^m$.
Its weight enumerator is $W_{\mathcal{R}(1,m)}(y) = 1 + (2^{m+1}-2)y^{2^{m-1}} + y^{2^m}$.
By the MacWilliams identity $W_C(y) = |C^\perp|^{-1} (1+y)^n W_{C^\perp}\!\left(\frac{1-y}{1+y}\right)$ with $C = \overline{\mathcal{H}}(m)$, $|C^\perp| = 2^{m+1}$, and $n = 2^m$, we obtain~\eqref{eq:WE_extended_hamming}.
Expanding via the binomial theorem yields~\eqref{eq:weight_extended_hamming}.
\end{proof}

\subsection{Probabilistic Preliminaries}

We recall several standard tools from probability theory.
The \emph{union bound} states that for events $E_1, \ldots, E_r$,
$$
\PP\!\left[\bigcup_{i=1}^r E_i\right] \le \sum_{i=1}^r \PP[E_i].
$$
The \emph{hypergeometric distribution} $\Hyp(N, K, n)$ models the number of successes in $n$ draws without replacement from a population of size $N$ containing $K$ successes:
$$
\PP[X = k] = \frac{\binom{K}{k}\binom{N-K}{n-k}}{\binom{N}{n}}, \qquad \max(0, n-N+K) \le k \le \min(n, K).
$$
For a formal power series $f(y) = \sum_s c_s y^s$, we write $[y^s] f(y) = c_s$ for the coefficient of $y^s$.
The \emph{Vandermonde identity} states that for non-negative integers $m$, $n$, $r$,
$$
\binom{m+n}{r} = \sum_{k=0}^{r} \binom{m}{k}\binom{n}{r-k}.
$$

\begin{lemma}[{\cite[Lemma~2.1 and Theorem~2.1 with $\theta = 1$]{kou1996}; see also~\cite{hui2014}}]\label{lem:hyp_pgf}
Let $X \sim \Hyp(N, M, s)$ and $d = \min(M, s)$.
Then there exist $p_1, \ldots, p_d \in (0, 1]$ such that $X$ has the same distribution as $B_1 + \cdots + B_d$, where $B_1, \ldots, B_d$ are independent Bernoulli random variables with $\EE[B_j] = p_j$.
Consequently, by independence and the standard formula for the variance of the hypergeometric distribution,
$$
\sum_{j=1}^{d} p_j(1-p_j) = \mathrm{Var}(X) = s \cdot \frac{M}{N} \cdot \frac{N-M}{N} \cdot \frac{N-s}{N-1}.
$$
\end{lemma}

\begin{remark}
\Cref{lem:hyp_pgf} is equivalent to the statement that the probability generating function $\EE[z^X]$ has only real, non-positive roots.
This also follows from the theory of real stable polynomials: the polynomial $(z+t)^M(1+t)^{N-M}$ is real stable as a product of real stable linear factors, and extracting the coefficient of $t^{N-s}$, which equals $\binom{N}{s}\,\EE[z^X]$, preserves real stability~\cite[Proposition~3.1(2)]{borcea2009negative}.
\end{remark}

\section{Main Results}\label{sec:main_results}

\subsection{LCD Codes from Subsets of $\FF_2^m$}\label{sec:shortening}

We review a method of constructing LCD codes with minimum distance $\ge 3$ proposed in~\cite{ishizuka2024}.
Let $n = 2^m - 1$ and let $S$ be an $s$-subset of $\FF_2^m \setminus \{0\}$ with $s \ge m$.
Define $H(S)$ to be the $m \times s$ matrix whose columns are the elements of $S$, and let $C(S)$ be the code with parity-check matrix $H(S)$.
Since the columns of $H(S)$ are distinct and nonzero, $C(S)$ has minimum distance at least $3$; it is a shortened Hamming code.
Let $M(S) = H(S)H(S)^T$.
If $M(S)$ is nonsingular, then $\rank H(S) \ge \rank M(S) = m$, so $H(S)$ has rank $m$, $C(S)$ is an $[s, s-m, \ge 3]$ code, and $H(S)$ is a generator matrix of $C(S)^\perp$.
By~\cref{thm:massey}, $C(S)^\perp$, and hence $C(S)$, is then LCD.
(The converse fails in general: $H(S)$ need not have rank $m$, for instance when $S$ lies in a hyperplane.)
Therefore, constructing an $[s, s-m, \ge 3]$ LCD code reduces to finding $S \subset \FF_2^m \setminus \{0\}$ of size $s$ such that $M(S)$ is nonsingular.
However, the number of candidates $\binom{n}{s}$ grows exponentially with $m$, so exhaustive search is infeasible for large $m$.

\subsection{The Probabilistic Method}

We overcome this computational barrier using the probabilistic method.
If $S$ is chosen uniformly at random among all $s$-subsets of $\FF_2^m \setminus \{0\}$ and $\PP[M(S) \text{ is singular}] < 1$, then there exists a choice of $S$ such that $C(S)$ is an $[s, s-m, \ge 3]$ LCD code.

Since $M(S) \in \FF_2^{m \times m}$ is singular if and only if $M(S)x = 0$ for some nonzero $x \in \FF_2^m$, the union bound gives
\begin{equation}\label{eq:nonLCD_prob}
    \PP[M(S) \text{ is singular}]
    \le \sum_{x \neq 0} \PP[M(S)x = 0].
\end{equation}
We now compute each term $\PP[M(S)x = 0]$.
For nonzero $x \in \FF_2^m$, let $C_x$ be the code with parity-check matrix whose columns are exactly the vectors in $\FF_2^m \setminus \langle x \rangle^\perp$, where $\langle x \rangle^\perp = \{v \in \FF_2^m : \langle v, x \rangle = 0\}$.
This code arises naturally in computing $\PP[M(S)x = 0]$, and its identification with the extended Hamming code is the key to obtaining an explicit formula.

\begin{theorem}\label{thm:simplex_puncture}
Let $m \ge 3$. The equivalence class of the code $C_x$ is independent of the choice of nonzero $x \in \FF_2^m$, and $C_x$ is equivalent to the extended Hamming code $\overline{\mathcal{H}}(m-1)$.
\end{theorem}

\begin{proof}
We first show independence from $x$.
Since $GL_m(\FF_2)$ acts transitively on hyperplanes, for any two nonzero vectors $x, x' \in \FF_2^m$ there exists $P \in GL_m(\FF_2)$ with $P(\langle x \rangle^\perp) = \langle x' \rangle^\perp$.
Then $P$ maps $\FF_2^m \setminus \langle x \rangle^\perp$ bijectively onto $\FF_2^m \setminus \langle x' \rangle^\perp$.
Hence $P H_x$ is a column permutation of $H_{x'}$, where $H_x$ and $H_{x'}$ denote the parity-check matrices of $C_x$ and $C_{x'}$.
Since $\ker(P H_x) = \ker(H_x)$, the codes $C_x$ and $C_{x'}$ are equivalent.

It remains to identify $C_{e_1}$.
The columns of its parity-check matrix are the $2^{m-1}$ vectors $v \in \FF_2^m$ with first coordinate $v_1 = 1$.
Since every such column has $v_1 = 1$, the first row of the parity-check matrix is $\1$, and every codeword $c \in C_{e_1}$ satisfies $\langle \1, c \rangle = 0$.
Hence $C_{e_1}$ is an even $[2^{m-1}, 2^{m-1}-m, \ge 3]$ code, and therefore $d(C_{e_1}) \ge 4$.
After deleting the constant first coordinate, the columns become all of $\FF_2^{m-1}$, so $C_{e_1}$ has minimum distance exactly $4$.
As the unique even $[2^{m-1}, 2^{m-1}-m, 4]$ code, $C_{e_1} \cong \overline{\mathcal{H}}(m-1)$.
\end{proof}

\begin{lemma}\label{lem:main_characterization}
For nonzero $x \in \FF_2^m$,
$$
M(S)x = \sum_{v \in S \setminus \langle x \rangle^\perp} v.
$$
In particular, $M(S)x = 0$ if and only if the columns of $H(S)$ outside $\langle x \rangle^\perp$ sum to zero.
\end{lemma}
\begin{proof}
Since $M(S) = \sum_{v \in S} vv^T$, we have
$M(S)x = \sum_{v \in S} v \langle v, x \rangle$.
For $v \in \langle x \rangle^\perp$, $\langle v, x \rangle = 0$; for $v \notin \langle x \rangle^\perp$, $\langle v, x \rangle = 1$.
Hence $M(S)x = \sum_{v \in S \setminus \langle x \rangle^\perp} v$.
\end{proof}

\begin{theorem}\label{thm:MSx}
For nonzero $x \in \FF_2^m$, $\PP[M(S)x = 0]$ is independent of $x$ and equals
$$
\PP[M(S)x = 0]
= \frac{\sum_{t=0}^{s} A_{t} \binom{2^{m-1}-1}{s-t}}{\binom{2^m-1}{s}},
$$
where $A_{t}$ is the number of codewords of weight $t$ in $\overline{\mathcal{H}}(m-1)$.
\end{theorem}
\begin{proof}
Let $N = 2^{m-1}$ and $T = |S \setminus \langle x \rangle^\perp|$.
Since exactly $N$ of the $2N-1$ nonzero vectors lie outside $\langle x \rangle^\perp$, the random variable $T$ follows the hypergeometric distribution $\Hyp(2N-1, N, s)$.

Given $T = t$, the $t$ elements of $S \setminus \langle x \rangle^\perp$ form a uniformly random $t$-subset of the $N$ columns of $C_x$.
By~\cref{lem:main_characterization}, $M(S)x = 0$ if and only if these $t$ columns sum to zero, i.e., their indicator vector is a codeword of $C_x \cong \overline{\mathcal{H}}(m-1)$.
The number of weight-$t$ codewords is $A_t$, and the number of weight-$t$ binary vectors of length $N$ is $\binom{N}{t}$, so
$$
\PP[M(S)x = 0 \mid T = t] = \frac{A_t}{\binom{N}{t}}.
$$
The result follows by the law of total probability:
\begin{align*}
\PP[M(S)x = 0]
&= \sum_{t=0}^{s} \frac{A_t}{\binom{N}{t}} \cdot \frac{\binom{N}{t}\binom{N-1}{s-t}}{\binom{2N-1}{s}}
= \frac{\sum_{t} A_t \binom{N-1}{s-t}}{\binom{2N-1}{s}}.
\end{align*}
Since $A_t = 0$ for odd $t$, the sum reduces to even $t = 2i$.
Independence from $x$ follows from~\cref{thm:simplex_puncture}.
\end{proof}

\begin{corollary}\label{cor:union_bound}
\begin{equation}\label{eq:union_bound}
\PP[M(S) \text{ is singular}]
\le (2^m-1) \cdot \frac{\sum_{i=0}^{\lfloor s/2 \rfloor} A_{2i} \binom{2^{m-1}-1}{s-2i}}{\binom{2^m-1}{s}}.
\end{equation}
\end{corollary}
\begin{proof}
Combine~\eqref{eq:nonLCD_prob} with~\cref{thm:MSx}.
\end{proof}

Let $R(m,s)$ denote the right-hand side of~\eqref{eq:union_bound}.
We can write $R(m,s)$ explicitly by substituting $A_{2i}$ given in \cref{lem:weight_extended_hamming} into \eqref{eq:union_bound}.
We computed $R(m,s)$ exactly for $6 \le m \le 12$ and all $2m \le s \le 2^m - 1 - 2m$, and verified $R(m,s) < 1$ (see the script in the appendix).
In this way, we obtain the following proposition:
\begin{proposition}\label{prop:small_m}
For $6 \le m \le 12$ and every integer $s$ with $2m \le s \le 2^m - 1 - 2m$, we have $R(m,s) < 1$.
Consequently, there exists an $[s, s-m, \ge 3]$ LCD code for each such $m$ and $s$.
\end{proposition}

\section{Analytic Bounds}\label{sec:analytic_bounds}

In this section, we show that the union bound~\eqref{eq:union_bound} proves the existence of $[s, s-m, \ge 3]$ LCD codes for all $4m \le s \le 2^m - 1 - 4m$ when $m \ge 6$; for $m = 6, 7, 8$ we use the direct evaluation of \cref{prop:small_m}.
Recall that $R(m, s)$ denotes the right-hand side of~\eqref{eq:union_bound}.
We first establish a symmetry.
By this symmetry, it suffices to show $R(m, s) < 1$ for all $4m \le s \le (2^m-1)/2$.

\begin{lemma}[Symmetry]\label{lem:symmetry}
For $m \ge 3$ and $m+1 \le s \le 2^m - 2 - m$, we have $R(m, s) = R(m, 2^m - 1 - s)$.
\end{lemma}
\begin{proof}
Let $n = 2^m - 1$ and fix a nonzero $x \in \FF_2^m$.
By~\cref{thm:MSx}, $R(m,s) = n \cdot \PP[M(S)x = 0]$, where $S$ is a uniformly random $s$-subset of $\FF_2^m \setminus \{0\}$.
The $(i,j)$ entry of $\sum_{v \in \FF_2^m \setminus \{0\}} vv^T$ counts the vectors $v$ with $v_i = v_j = 1$; this number is $2^{m-1}$ if $i = j$ and $2^{m-2}$ otherwise, which is even since $m \ge 3$.
Hence $\sum_{v \in \FF_2^m \setminus \{0\}} vv^T = 0$ over $\FF_2$, and therefore $M(S) = M(\overline{S})$, where $\overline{S} = (\FF_2^m \setminus \{0\}) \setminus S$.
Since $\overline{S}$ is a uniformly random $(n-s)$-subset of $\FF_2^m \setminus \{0\}$, we obtain $\PP[M(S)x = 0] = \PP[M(\overline{S})x = 0]$, that is, $R(m,s) = R(m, n-s)$.
\end{proof}

We express $R(m,s)$ via generating functions.
Let $N = 2^{m-1}$.
Applying \cref{lem:weight_extended_hamming} with $m-1$ in place of $m$, we have
\begin{multline*}
W_{\overline{\mathcal{H}}(m-1)}(y) \\
= \frac{1}{2^m}\left((1+y)^N + (1-y)^N + (2^m-2)(1-y^2)^{N/2}\right).
\end{multline*}
From~\cref{thm:MSx},
$$
R(m,s) = (2^m - 1) \sum_t A_t \binom{N-1}{s-t} \Big/ \binom{2N-1}{s}.
$$
The numerator is the coefficient $[y^s]\, W_{\overline{\mathcal{H}}(m-1)}(y) (1+y)^{N-1}$, giving
\begin{equation}\label{eq:R_decomposition}
R(m, s) = \frac{2^m-1}{2^m}\left(1 + \frac{P_2(s)}{P_1(s)} + (2^m-2)\frac{P_3(s)}{P_1(s)}\right),
\end{equation}
where
\begin{align*}
P_1(s) &= [y^s](1+y)^{2N-1} = \binom{2N-1}{s},\\
P_2(s) &= [y^s](1-y)^N(1+y)^{N-1},\\
P_3(s) &= [y^s](1-y^2)^{N/2}(1+y)^{N-1}.
\end{align*}

\begin{lemma}\label{lem:P3_bound}
For $m \ge 2$ and $1 \le s \le 2N-1$,
$$
\left|\frac{P_3(s)}{P_1(s)}\right| \le \exp\!\left(-\frac{3s}{8}\left(1 - \frac{s}{2N-1}\right)\right).
$$
In particular, $|P_3(s)/P_1(s)| < 4^{-m}$ for $m \ge 9$ and $4m \le s \le (2^m-1)/2$.
\end{lemma}
\begin{proof}
We first show that $P_3(s)/P_1(s) = \EE[(-1)^K]$ where $K \sim \Hyp(2N-1,\, N/2,\, s)$.
By the Vandermonde identity, $\binom{2N-1}{s} = \sum_{k} \binom{N/2}{k}\binom{3N/2-1}{s-k}$, so
$$
\frac{P_3(s)}{P_1(s)} = \frac{\sum_k (-1)^k \binom{N/2}{k}\binom{3N/2-1}{s-k}}{\sum_k \binom{N/2}{k}\binom{3N/2-1}{s-k}} = \EE[(-1)^K].
$$
By~\cref{lem:hyp_pgf}, $K$ has the same distribution as $B_1 + \cdots + B_d$, where $B_1, \ldots, B_d$ are independent Bernoulli random variables with $\EE[B_j] = p_j \in (0,1]$.
By independence,
$$
\left|\EE[(-1)^K]\right| = \prod_{j=1}^{d} \left|\EE[(-1)^{B_j}]\right| = \prod_{j=1}^{d} |1 - 2p_j|.
$$
Since $(1-2p)^2 = 1 - 4p(1-p) \le e^{-4p(1-p)}$ (using $1 - u \le e^{-u}$), we obtain
\begin{equation}\label{eq:char_var_bound}
\left|\EE[(-1)^K]\right| \le \exp\!\left(-2\sum_j p_j(1-p_j)\right) = e^{-2\,\mathrm{Var}(K)},
\end{equation}
where the equality is the second part of~\cref{lem:hyp_pgf}.
Since $K \sim \Hyp(2N-1,\, N/2,\, s)$, the same lemma gives
$$
\mathrm{Var}(K) = s \cdot \frac{N/2}{2N-1} \cdot \frac{3N/2-1}{2N-1} \cdot \frac{2N-1-s}{2N-2}.
$$
For $m \ge 2$: $(N/2)(3N/2-1)/(2N-1)^2 \ge 3/16$ and $(2N-1-s)/(2N-2) \ge (2N-1-s)/(2N-1)$, so
$$
\mathrm{Var}(K) \ge \frac{3s}{16}\left(1 - \frac{s}{2N-1}\right).
$$
This gives the stated bound.

For the ``in particular'' part: when $m \ge 9$ and $4m \le s \le (2^m-1)/2$, the function $s \mapsto s(1 - s/(2^m-1))$ is increasing on this range, so the minimum is at $s = 4m$:
$$
2\,\mathrm{Var}(K) \ge \frac{3m}{2}\left(1 - \frac{4m}{2^m-1}\right).
$$
For $m \ge 9$: $4m/(2^m-1) \le 36/511$, so $(3/2)(1 - 36/511) = 1425/1022 > \ln 4$, and therefore $2\,\mathrm{Var}(K) > m \ln 4$, which gives $|P_3/P_1| < 4^{-m}$.
\end{proof}

\begin{lemma}\label{lem:P2_bound}
For $m \ge 9$ and $2m \le s \le 2N - 1 - 2m$, we have $|P_2(s)|/P_1(s) < 4^{-m}$.
\end{lemma}
\begin{proof}
Since $(1-y)^N(1+y)^{N-1} = (1-y)(1-y^2)^{N-1}$, we have $|P_2(s)| = \binom{N-1}{\lfloor s/2 \rfloor}$.
By the Vandermonde identity, $\binom{2N-1}{s} \ge \binom{N-1}{\lfloor s/2 \rfloor} \cdot \binom{N}{\lceil s/2 \rceil}$, so
$$
\frac{|P_2(s)|}{P_1(s)} \le \frac{1}{\binom{N}{\lceil s/2 \rceil}} \le \frac{1}{\binom{N}{m}}.
$$
For $N = 2^{m-1}$ and $m \ge 9$: $\binom{N}{m} \ge (N/m)^m = (2^{m-1}/m)^m > 4^m$.
\end{proof}

\begin{theorem}\label{thm:asymptotic}
For $m \ge 6$ and $4m \le s \le 2^m - 1 - 4m$, there exists a binary LCD $[s, s-m, \ge 3]$ code.
\end{theorem}
\begin{proof}
By~\cref{lem:symmetry}, it suffices to show $R(m, s) < 1$ for $4m \le s \le (2^m-1)/2$.
For $m = 6, 7, 8$, we verify $R(m,s) < 1$ for all $2m \le s \le (2^m-1)/2$ by direct computation (\cref{prop:small_m}), which covers the range $s \ge 4m$.
For $m \ge 9$ and $s \ge 4m$, we use~\eqref{eq:R_decomposition} with~\cref{lem:P3_bound,lem:P2_bound}:
\begin{align*}
R(m, s)
&\le (1 - 2^{-m})\bigl(1 + |P_2|/P_1 + (2^m-2) \cdot |P_3|/P_1\bigr)\\
&< (1 - 2^{-m})(1 + 4^{-m} + (2^m-2) \cdot 4^{-m})\\
&= (1 - 2^{-m})(1 + (2^m - 1) \cdot 4^{-m})\\
&= (1 - 2^{-m})(1 + 2^{-m} - 4^{-m})\\
&= 1 - 2 \cdot 4^{-m} + 8^{-m}\\
&< 1.
\end{align*}
\end{proof}

\begin{remark}\label{rem:explicit}
The conclusion of \cref{thm:asymptotic} also follows from an explicit construction, which moreover covers the whole range $m \le s \le 2^m - 1 - m$ for every $m \ge 6$.
It uses two facts.
First, if $U \le \FF_2^m$ is a subspace of dimension at least $3$ and $a \in \FF_2^m$, then $\sum_{v \in a + U} vv^T = |U|\,aa^T + a u_0^T + u_0 a^T + \sum_{u \in U} uu^T = 0$, where $u_0 = \sum_{u \in U} u = 0$, $|U|$ is even, and $\sum_{u \in U} uu^T = 0$ by the computation in the proof of \cref{lem:symmetry} applied to a basis of $U$.
Second, if $B = \{e_1, \ldots, e_m\}$ and $W$ is a set of nonzero vectors of a self-orthogonal code $D \subseteq \FF_2^m$, then $M(B \cup W) = I + \sum_{w \in W} ww^T$ satisfies $(M(B \cup W))^2 = I$, since $\langle w, w' \rangle = 0$ for all $w, w' \in W$; in particular $M(B \cup W)$ is nonsingular.
Let $k = \lfloor m/2 \rfloor \ge 3$, let $D = \langle e_1 + e_2, e_3 + e_4, \ldots, e_{2k-1} + e_{2k} \rangle$ and $U = \langle e_1 + e_2, e_3 + e_4, e_5 + e_6 \rangle \subseteq D$.
Exactly $J = 2^{m-3} - 2^{k-3} - (m-3)$ cosets of $U$ are disjoint from $B \cup D$.
Taking $S$ to be the union of $B$, any $w \le 2^k - 1$ nonzero vectors of $D$, and any $j \le J$ of these cosets, we obtain $M(S) = I + \sum_{w \in W} ww^T$, which is nonsingular, and $|S| = m + w + 8j$ takes every value from $m$ to $2^m - 1 - 7m + 24$.
By $M(S) = M(\overline{S})$ (see the proof of \cref{lem:symmetry}) the complements cover the values from $7m - 24$ to $2^m - 1 - m$, and the two ranges together cover $[m, 2^m - 1 - m]$ for $m \ge 6$.
For $s = 2^m - 1 - m$, the existence of such a code is also given by~\cite[Theorem~14]{ishizuka2024}.
We checked by computer that this construction gives a nonsingular $M(S)$ for every $m \le s \le 2^m - 1 - m$ and $6 \le m \le 11$.
\end{remark}

\section{Applications}\label{sec:applications}

We apply our probabilistic method to determine $d_2^E(n,n-m)$ for codimensions $m=9$ and $m=10$.

\subsection{Complete Results for Codimension $9$}

We completely determine $d_2^E(n,n-9)$ for all $n$.
It is known~\cite[Table~3]{harada2019}, \cite[Tables~1 and~2]{bouyuklieva2021} that
\begin{equation}\label{eq:known-m9-small}
d_2^E(n,n-9) =
\begin{cases}
9 & \text{if } n = 10,\\
6 & \text{if } n \in \{11, 12, 13, 15, 17\},\\
5 & \text{if } n \in \{14, 16, 18, 19, \ldots, 22\},\\
4 & \text{if } n \in \{23, \ldots, 40\}.
\end{cases}
\end{equation}
By~\cite{ishizuka2024},
\begin{equation}\label{eq:known-m9-large}
d_2^E(n,n-9) =
\begin{cases}
3 & \text{if } n = 502,\\
2 & \text{if } n \ge 503.
\end{cases}
\end{equation}
It remains to determine $d_2^E(n,n-9)$ for $n \in \{41, \ldots, 501\}$.

We collect upper bounds on $d_2^E(n,n-9)$.
By the Hamming (sphere-packing) bound, any binary $[n, n-9, 5]$ code satisfies $1 + n + \binom{n}{2} \le 2^9 = 512$, which fails for $n \ge 32$.
Hence $d_2^E(n,n-9) \le 4$ for all $n \ge 32$.
Furthermore, by~\cite[Theorem~14]{ishizuka2026}, any LCD $[n,n-9,d]$ code with $d \ge 4$ and $n \ge 152$ must satisfy $n \equiv 1 \pmod{2}$ and $n \le 247$.
Therefore $d_2^E(n,n-9) \le 3$ for all even $n \ge 152$ and all $n \ge 248$.

We complete the determination of $d_2^E(n,n-9)$ by establishing the existence of LCD $[n,n-9]$ codes that meet the above upper bounds.
\cref{cor:union_bound} proves the existence of $[s, s-9, \ge 3]$ LCD codes for all $s$ with $17 \le s \le 494$, with no gaps.
In particular,
\begin{equation}\label{eq:ub-m9}
d_2^E(n, n-9) \ge 3 \quad \text{for } 41 \le n \le 494.
\end{equation}
By computer search, we constructed LCD $[n, n-9, 4]$ codes for all $n \in \{41, \ldots, 151\}$ and odd $n \in \{153, \ldots, 247\}$ ($159$ values), and LCD $[n, n-9, 3]$ codes for $n \in \{495, \ldots, 501\}$ ($7$ values); see~\cite{github_repo} for the construction data and verification scripts.
These constructions show that
\begin{equation}\label{eq:cap-m9}
d_2^E(n,n-9) \ge 4 \quad \text{for } n \in \{41, \ldots, 151\} \cup \{153, 155, \ldots, 247\},
\end{equation}
\begin{equation}\label{eq:lcd-d3-m9}
d_2^E(n,n-9) \ge 3 \quad \text{for } n \in \{495, \ldots, 501\}.
\end{equation}

\cref{tab:m9_bounds} summarizes how the upper and lower bounds combine to determine $d_2^E(n,n-9)$ for each range of $n$.
From \eqref{eq:known-m9-small}--\eqref{eq:lcd-d3-m9}, we have the following theorem.

\begin{table}[htb]
\centering
\caption{Determination of $d_2^E(n,n-9)$: sources of upper and lower bounds.}\label{tab:m9_bounds}
\begin{tabular}{ccll}
\hline
$n$ & $d_2^E$ & Lower bound & Upper bound \\
\hline
$10$--$40$ & $9$--$4$ & \cite{harada2019,bouyuklieva2021} & \cite{harada2019,bouyuklieva2021} \\
$41$--$151$ & $4$ & construction~\cite{github_repo} & Hamming bound \\
odd $153$--$247$ & $4$ & construction~\cite{github_repo} & Hamming bound \\
even $152$--$246$ & $3$ & \cref{cor:union_bound} & \cite{ishizuka2026} ($n$ even $\Rightarrow d \le 3$) \\
$248$--$494$ & $3$ & \cref{cor:union_bound} & \cite{ishizuka2026} ($n > 247 \Rightarrow d \le 3$) \\
$495$--$501$ & $3$ & construction~\cite{github_repo} & \cite{ishizuka2024} \\
$502$ & $3$ & \cite{ishizuka2024} & \cite{ishizuka2024} \\
$\ge 503$ & $2$ & \cite{ishizuka2024} & \cite{ishizuka2024} \\
\hline
\end{tabular}
\end{table}

\begin{theorem}[Complete Determination for Codimension $9$]\label{thm:complete-m9}
Let $d_2^E(n,n-9)$ be the largest minimum distance among binary LCD $[n,n-9]$ codes. Then
\[
d_2^E(n,n-9) =
\begin{cases}
9 & \text{if } n = 10,\\
6 & \text{if } n \in \{11, 12, 13, 15, 17\},\\
5 & \text{if } n \in \{14, 16, 18, 19, \ldots, 22\},\\
4 & \text{if } n \in \{23, \ldots, 151\} \cup \{153, 155, \ldots, 247\},\\
3 & \text{if } n \in \{152, 154, \ldots, 246\} \cup \{248, \ldots, 502\},\\
2 & \text{if } n \ge 503.
\end{cases}
\]
\end{theorem}

\subsection{Results for Codimension $10$}

We now determine $d_2^E(n,n-10)$ for previously open values.
It is known~\cite[Table~3]{harada2019}, \cite[Tables~1 and~2]{bouyuklieva2021} that
\begin{equation}\label{eq:known-m10-small}
d_2^E(n,n-10) =
\begin{cases}
11 & \text{if } n = 11,\\
7 & \text{if } n = 12,\\
6 & \text{if } n \in \{13, \ldots, 20\} \cup \{22\},\\
5 & \text{if } n \in \{21\} \cup \{23, \ldots, 30\},\\
4 & \text{if } n \in \{34, \ldots, 40\}.
\end{cases}
\end{equation}
The values $d_2^E(n,n-10)$ for $n \in \{31,32,33\}$ satisfy $d_2^E(n,n-10) \in \{4,5\}$ and remain undetermined.
By~\cite{ishizuka2024},
\begin{equation}\label{eq:known-m10-large}
d_2^E(n,n-10) =
\begin{cases}
3 & \text{if } n = 1013,\\
2 & \text{if } n \ge 1014.
\end{cases}
\end{equation}
It remains to determine $d_2^E(n,n-10)$ for $n \in \{31,32,33\} \cup \{41, \ldots, 1012\}$.

We collect upper bounds on $d_2^E(n,n-10)$.
By the Hamming bound, any binary $[n, n-10, 5]$ code satisfies $1 + n + \binom{n}{2} \le 2^{10} = 1024$, which fails for $n \ge 45$.
Hence $d_2^E(n,n-10) \le 4$ for all $n \ge 45$.
For $n \in \{41, \ldots, 44\}$, the same bound $d(n,n-10) \le 4$ is confirmed by~\cite{codetables}.
Furthermore, by~\cite[Theorem~14]{ishizuka2026}, any LCD $[n,n-10,d]$ code with $d \ge 4$ and $n \ge 311$ must satisfy $n \equiv 0 \pmod{2}$ and $n \le 502$.
Therefore $d_2^E(n,n-10) \le 3$ for all odd $n \ge 311$ and all $n \ge 503$.

\cref{cor:union_bound} proves the existence of $[s, s-10, \ge 3]$ LCD codes for all $s$ with $20 \le s \le 1003$, with no gaps.
In particular,
\begin{equation}\label{eq:ub-m10}
d_2^E(n, n-10) \ge 3 \quad \text{for } 41 \le n \le 1003.
\end{equation}
Combining~\eqref{eq:ub-m10} with the nonexistence theorem from~\cite{ishizuka2026}, we obtain
\begin{equation}\label{eq:d3-m10}
d_2^E(n, n-10) = 3 \quad \text{for odd } n \in \{311, \ldots, 501\} \text{ and } n \in \{503, \ldots, 1003\}.
\end{equation}
This determines $d_2^E(n,n-10)$ for $597$ previously open values.

By computer search~\cite{github_repo}, we constructed LCD $[n, n-10, 4]$ codes for $337$ of the $366$ values of $n$ in $\{41, \ldots, 310\} \cup \{312, 314, \ldots, 502\}$, and LCD $[n, n-10, 3]$ codes for $n \in \{1004, \ldots, 1012\}$ ($9$ values).
These constructions show that
\begin{equation}\label{eq:lcd-d3-m10}
d_2^E(n,n-10) \ge 3 \quad \text{for } n \in \{1004, \ldots, 1012\}.
\end{equation}

\cref{tab:m10_bounds} summarizes how the upper and lower bounds combine.

\begin{table}[htb]
\centering
\caption{Determination of $d_2^E(n,n-10)$: sources of upper and lower bounds.}\label{tab:m10_bounds}
\begin{tabular}{ccll}
\hline
$n$ & $d_2^E$ & Lower bound & Upper bound \\
\hline
$11$--$40$ & $11$--$4$ & \cite{harada2019,bouyuklieva2021} & \cite{harada2019,bouyuklieva2021} \\
$41$--$310$\textsuperscript{$\dagger$} & $4$ & construction~\cite{github_repo} & Hamming bound / \cite{codetables} \\
even $312$--$502$ & $4$ & construction~\cite{github_repo} & Hamming bound \\
odd $253$--$309$\textsuperscript{$\ddagger$} & $\{3,4\}$ & \cref{cor:union_bound} & open \\
odd $311$--$501$ & $3$ & \cref{cor:union_bound} & \cite{ishizuka2026} ($n$ odd $\Rightarrow d \le 3$) \\
$503$--$1003$ & $3$ & \cref{cor:union_bound} & \cite{ishizuka2026} ($n > 502 \Rightarrow d \le 3$) \\
$1004$--$1012$ & $3$ & construction~\cite{github_repo} & \cite{ishizuka2024} \\
$1013$ & $3$ & \cite{ishizuka2024} & \cite{ishizuka2024} \\
$\ge 1014$ & $2$ & \cite{ishizuka2024} & \cite{ishizuka2024} \\
\hline
\multicolumn{4}{l}{\textsuperscript{$\dagger$}Excluding $29$ odd values in $\{253,\ldots,309\}$.} \\
\multicolumn{4}{l}{\textsuperscript{$\ddagger$}$29$ undetermined odd values.}
\end{tabular}
\end{table}

From \eqref{eq:known-m10-small}--\eqref{eq:lcd-d3-m10}, we have the following theorem.

\begin{theorem}[Partial Determination for Codimension $10$]\label{thm:partial-m10}
The values of $d_2^E(n,n-10)$ are determined for all $n$ except $n \in \{31,32,33\}$ and $29$ odd values of $n$ in $\{253, \ldots, 309\}$.
For the undetermined cases, $d_2^E(n,n-10) \in \{4,5\}$ when $n \in \{31,32,33\}$ and $d_2^E(n,n-10) \in \{3,4\}$ when $n \in \{253, 255, \ldots, 309\}$.
\end{theorem}

An extensive computational search using randomized greedy algorithms over multiple days did not yield LCD $[n, n-10, 4]$ codes for the $29$ remaining odd values in $\{253, \ldots, 309\}$.

\section{Conclusion}\label{sec:conclusion}

We developed a probabilistic method for proving the existence of binary LCD codes with minimum distance $\ge 3$ via the union bound applied to shortened Hamming codes.
The method yields a closed-form expression (\cref{cor:union_bound}) that can be evaluated exactly for any codimension $m$.

The union bound certifies existence for $2m \le s \le 2^m - 1 - 2m$ when $6 \le m \le 12$ (\cref{prop:small_m}), and our analysis in \cref{thm:asymptotic} establishes this for $4m \le s \le 2^m - 1 - 4m$ and all $m \ge 6$; sharper estimates of the ratio $P_3/P_1$ in~\eqref{eq:R_decomposition} would narrow this gap.
The explicit construction of \cref{rem:explicit} shows that LCD $[s, s-m, \ge 3]$ codes exist for every $m \ge 6$ and every $m \le s \le 2^m - 1 - m$.
A natural question for the probabilistic approach is the asymptotic behaviour of the probability that $M(S)$ is nonsingular for a random $s$-subset $S$.

It would also be interesting to extend the approach to ternary and quaternary Hermitian LCD codes.
Adapting the method to prove existence of LCD codes with minimum distance $d \ge 4$ is also a natural extension.

\section*{Acknowledgement}
This work was supported by JSPS KAKENHI Grant Number JP25K17290.

\section*{Appendix: SageMath Script}

The following script evaluates the union bound~\eqref{eq:union_bound} for each $m$ and $s$, determining the range of $s$ for which existence is proved.

\begin{lstlisting}[caption={SageMath script for numerical evaluation of the union bound.},label={lst:numerical_analysis}]
def P_MSx_formula(m, s):
    n = 2^m - 1
    N = 2^(m-1)
    Nh = 2^(m-2)
    den = N * binomial(n, s)
    num = 0
    for i in range(s//2 + 1):
        t = 2*i
        bracket = binomial(N, t) + (-1)^i * (N-1) * binomial(Nh, i)
        num += bracket * binomial(N-1, s-t)
    return num, den

def union_bound_holds(m, s):
    num, den = P_MSx_formula(m, s)
    n = 2^m - 1
    return n * num < den

for m in range(6, 13):
    n = 2^m - 1
    good_s = []
    for s in range(m+1, n-m+1):
        if union_bound_holds(m, s):
            good_s.append(s)
    if good_s:
        print(f"m={m}: [s,s-{m},>=3] LCD exists for "
              f"s in [{good_s[0]},{good_s[-1]}]")
        full = set(range(good_s[0], good_s[-1]+1))
        gaps = sorted(full - set(good_s))
        if gaps:
            print(f"  gaps: {gaps}")
        else:
            print(f"  no gaps")
    else:
        print(f"m={m}: no s works")
# Output:
# m=6: [s,s-6,>=3] LCD exists for s in [8,55]
#   no gaps
# m=7: [s,s-7,>=3] LCD exists for s in [11,116]
#   no gaps
# m=8: [s,s-8,>=3] LCD exists for s in [14,241]
#   no gaps
# m=9: [s,s-9,>=3] LCD exists for s in [17,494]
#   no gaps
# m=10: [s,s-10,>=3] LCD exists for s in [20,1003]
#   no gaps
# m=11: [s,s-11,>=3] LCD exists for s in [22,2025]
#   no gaps
# m=12: [s,s-12,>=3] LCD exists for s in [24,4071]
#   no gaps
\end{lstlisting}

\end{document}